\documentclass[final]{preamble/manuscript}
\AtEndDocument{
    \printbib
}

\newcommand*{\F}{\mathbb{F}}
\DeclareMathOperator{\PGL}{PGL}
\DeclareMathOperator{\PSL}{PSL}
\DeclareMathOperator{\PSU}{PSU}
\DeclareMathOperator{\RD}{RD}
\DeclareMathOperator{\ed}{ed}
\DeclareMathOperator{\diag}{diag}
\DeclareMathOperator{\Mult}{Mult}

\NewTblrEnviron{papertable}
\SetTblrInner[papertable]{
    hlines,
    vlines,
}

\Crefname{problem}{Problem}{Problems}

\NewEditorCommands{nb}{jd_purple}
\NewEditorCommands{cgg}{red}
\NewEditorCommands{RS}{jd_red}

\title[On the Resolvent Degree of $\PSL(n, q)$]
    {\boldmath On the Resolvent Degree of \texorpdfstring{$\PSL(n, q)$}{PSL(n, q)}}

\author{
    Nawal Baydoun\orcid{0009-0007-1393-4872} and
    Jonathan Delgado\orcid{0009-0005-8120-8499}
}

\affiliation %
{Department of Mathematics, University of California, Irvine, CA 92697, USA}
{nbaydoun@uci.edu}

\affiliation %
{Department of Mathematics, University of California, Irvine, CA 92697, USA}
{jonathan.delgado@uci.edu}

\date{} %

\begin{document}\maketitle
\begin{abstract}
    We establish nontrivial upper bounds on the resolvent degree of the projective special linear groups $\PSL(n,q)$.
    This is the first infinite family of finite simple groups of Lie type in unbounded rank for which direct $\RD$-bounds are obtained, which is an extension of the work on alternating and sporadic groups and the family $\PSU(3,q)$.
    We use invariant theory to reduce the problem to computing low-degree coefficients of Molien series for certain projective representations. We are mainly interested in coefficients of degrees $2$, $3$, and $4$, and we compute them by counting orbits on multisets of projective points for $n \geq 3$, and by using character theory and power maps on conjugacy classes for $n=2$. The explicit upper bounds on $\RD(\PSL(n,q))$ are obtained using these invariant forms.
\end{abstract}
\printtableofcontents

\section{Introduction}
One of the classical problems in mathematics is to understand the roots of polynomial equations in terms of their coefficients. For the general degree-$n$ polynomial
\[
    P(z) = z^n+a_1z^{n-1}+\cdots + a_n,
\]
where the coefficients $a_1, \ldots, a_n$ are independent parameters, a natural question is how many parameters are needed to express its roots through a finite sequence of intermediate algebraic problems. 
Resolvent degree measures this complexity. Roughly speaking, $\RD(n)$ describes the least number of parameters needed at any individual step in such a sequence.

However, reducing the number of parameters needed to solve a polynomial is a problem that precedes the formal definition of resolvent degree. It begins with the work of Tschirnhaus \cite{Tschirnhaus1683} in $1683$ and then was developed by Hamilton, Sylvester, Klein, Hilbert and others. See \cite[\S1.6]{farbResolventDegreeHilberts2020} for a full history. The resolvent degree was explicitly defined for the first time in \cite{brauerResolventProblem1975} by Brauer in $1975$, and it was later developed more geometrically by Farb and Wolfson in \cite{farbResolventDegreeHilberts2020}.

In this terminology, Hilbert's Sextic Conjecture, his Thirteenth Problem, and his Octic Conjecture predict that
$\RD(6) = 2$, $\RD(7)=3$, and $ \RD(8) = 4$, respectively.
All three conjectures remain open. More generally, there are no nontrivial lower bounds currently known for $\RD(n)$, so it is not known whether $\RD(n) > 1$ for any $n$.

Farb and Wolfson extended resolvent degree to an invariant $\RD(G)$ of a finite group $G$. For the symmetric group, they proved $\RD(n) = \RD(S_n)$. Moreover, in \cite[Theorem~3.3]{farbResolventDegreeHilberts2020} they showed that $\RD(G)$ is controlled by the simple factors in a Jordan-Hölder decomposition, which motivated the problem of determining $\RD(G)$ for all finite simple groups, posed in \cite[Problem~3.5]{farbResolventDegreeHilberts2020}. 

The classification of finite simple groups reduces the problem to cyclic groups, alternating groups, groups of Lie type, and the $26$ sporadic groups. The abelian case was proven by Farb and Wolfson in \cite[Corollary~3.4]{farbResolventDegreeHilberts2020}. Specifically, they proved that $\RD(A)=1$ for every nontrivial finite abelian group $A$. Moreover, some work has been done to establish upper bounds for alternating and sporadic groups and more recently for the family $\PSU(3,q)$~\cite{christoffersonResolventDegreePSU3q2025}. In this paper, we extend this work to study projective special linear groups $\PSL(n,q)$ and give explicit upper bounds on their resolvent degree.

 \begin{restatable}
        [Resolvent degree bounds for $\PSL(n,q), n \geq 3$]{theorem}{RDforPSLn}
        \label{rd_psln}
        Let $n\geq 3$, and let $V$ be the augmentation representation for the natural action of $\PSL(n,q)$ on $\P^{n-1}(\F_q)$. Define $d(n,q) \eqdef \dim V = (q^n-q)/(q-1)$. If $d(n,q) \geq 72 $, then
    \[
        \RD(\PSL(n,q))
        \leq d(n,q) - 4
        -\min \set*{
            m_4(V)-1, \, \left\lfloor \log_4 \paren*{ \frac{4(d(n,q)+2)}{73} } \right\rfloor
        }.
    \]
\end{restatable}
To obtain these bounds, we follow ideas that go back to Klein's work on the quintic \cite{Klein1884}. For a more modern treatment, see \cite{shurmanGeometryQuintic1997}.
Briefly, invariant forms on a projective representation of $G$ define $G$-invariant projective subvarieties, which can be used to bound the resolvent degree. The invariant-theoretic data is controlled by low-degree Molien coefficients, which measure the dimensions of spaces of invariant homogeneous polynomials. Our main computational problem is therefore to determine low-degree Molien coefficients for suitable projective representations of $\PSL(n,q)$ and to use the resulting invariant forms to obtain uniform upper bounds on $\RD(\PSL(n,q))$.

We treat the cases $n=2$ and $n \geq 3$ separately. For $\PSL(2,q)$, we use character theory together with the power maps on conjugacy classes to compute the relevant Molien coefficients, taking into account the projective representations coming from the Schur covers. 
For $n \geq 3$, we instead use the natural action of $\PSL(n,q)$ on the points of $\P^{n-1}(\F_q)$. The corresponding permutation representation decomposes as the direct sum of the trivial and the augmentation representations. This reduces the computation of the low-degree Molien coefficients of $V$ to counting the orbits on multisets of projective points. In degree $4$, the remaining orbit count is expressed in terms of cross-ratios and computed using Burnside's lemma.

\begin{mainresults}
    In \cref{sec:prelim}, we recall the background on resolvent degree, projective representations and Schur covers, and Molien coefficients needed throughout the paper. 

    In \cref{sec:PSLn}, we consider $\PSL(n,q)$ for $n \geq 3$. Using the natural action on $\P^{n-1}(\F_q)$, we compute the low-degree Molien coefficients of the corresponding augmentation representation by counting orbits on multisets of projective points and obtain \cref{rd_psln}.
    The quartic coefficient is determined explicitly in \cref{prop:molien_PSLn}, and its computation reduces to a cross-ratio orbit count.

    In \cref{sec:PSL2} we treat $\PSL(2,q)$ separately. The projective representation in this case is different than the augmentation representation used for $n \geq 3$, so we compute the Molien coefficients using character theory and power maps on conjugacy classes. The Molien coefficients depend on the parity of $q$ and, when $q$ is odd, on its congruence conditions. Using these calculations, we get explicit resolvent degree bounds for $\PSL(2,q)$.

    \begin{theorem}[Resolvent degree bounds for $\PSL(2, q)$]
        For $q=2^f \geq 8$, under the hypotheses of \cref{thm:PSL2-RD-even}, we have 
        \[
            \RD(\PSL(2,q))
            \leq
            q-3- \left \lfloor \log_4 \left(\frac{4(q+1)}{9}\right) \right \rfloor.
        \]
        For $q\geq13$ odd and $q\notin \{17,41\}$,
        \cref{thm:PSL2-RD-odd} gives 
        \[
        \RD(\PSL(2,q)) \leq \begin{cases}
            \displaystyle \frac{q-5}{2}-\left \lfloor \log_4 \left (\frac{2(q+3)}{13} \right ) \right \rfloor, & q \equiv 3 \pmod 8, \\[4mm]
            \displaystyle
            \frac{q-3}{2}- \left \lfloor \log_4 \left(\frac{2(q+5)}{5} \right) \right \rfloor, & q \equiv 1,5,7 \pmod 8.
        \end{cases}
        \]
    \end{theorem}
    Since $\PSL(2,q) \cong \PSU(2,q)$, these bounds extend the computations in \cite[Appendix~A, Table~1]{christoffersonResolventDegreePSU3q2025} to uniform bounds for prime powers $q$ in the stated ranges, using explicit formulas for Molien coefficients. 
    \cref{thm:PSL2-RD-even,thm:PSL2-RD-odd} also give optimized bounds in terms of the number of quartic invariants satisfying the numerical conditions of \cref{theorem:2.2:chris}. Applying the general bounds at individual $q$ values can give sharper estimates than the closed forms. 
   
    For the cases outside the range of our uniform bound, we obtain the following upper bounds.
    \needspace{4\baselineskip} %
    \begin{restatable}[Resolvent degree bounds for exceptional $\PSL(n, q)$]{theorem}{RDforExceptionalPSL}
        \label{thm:small-PSLn}
        
        \hfill
        \begin{center}
        \begin{tblr}{
            columns = {c},
            rows = {mode = math},
        }
            \RD(\PSL(2,17))\leq 6 &
            \RD(\PSL(2,41))\leq 18 
            &
            \RD(\PSL(3,3)) \leq 8
            \\
            \RD(\PSL(3,4)) \leq 4 & 
            \RD(\PSL(3,5)) \leq 25 &
            \RD(\PSL(3,7)) \leq 51
            \\
            \RD(\PSL(4,3)) \leq 22  
            &
            \RD(\PSL(5,2)) \leq 25 
            & 
            \RD(\PSL(6,2)) \leq 57 
            \\
        \end{tblr}
        \end{center}
        \end{restatable}

\end{mainresults}

While preparing this paper, we learned of independent work by Reichstein and Scavia, who prove that $\RD(S_N)\leq N-2-\lfloor\sqrt{N-2}\rfloor$ for $N\geq5$ \cite[Theorem~1.2]{reichsteinResolventDegreeGeneral2026}.
The natural action on $\P^{n-1}(\F_q)$ embeds $\PSL(n,q)$ in $S_N$ with $N=(q^n-1)/(q-1)$, and $N$ is the minimal faithful permutation degree of $\PSL(n,q)$ unless $(n,q) \in \set*{(2,5),(2,7),(2,9),(2,11),(4,2)}$ \cite[Table~4]{guestMaximumOrdersElements2013c}.
Since $H \leq G$ implies $\RD(H) \leq \RD(G)$ \cite[Lemma~3.13]{farbResolventDegreeHilberts2020}, 
then \cite{reichsteinResolventDegreeGeneral2026} give a stronger upper bound throughout the range of \cref{rd_psln} and for the exceptional pairs $(n,q) \in \set*{(3,5),(3,7),(5,2),(6,2)}$ in \cref{thm:small-PSLn}.
For $\PSL(2, q)$, this permutation bound is stronger for even $q\geq32$ and agrees with ours at $q=16$. Our stated bounds are stronger at $q=8$ and for odd $q\geq13$.

\begin{aistatement}
    We used GPT Astra to review mathematical arguments, suggest simplifications to proofs wherever possible, and check grammar.
    We wrote the paper, and incorporated any suggestions only after working through all of the details.
    GPT Astra was also used to simplify our existing codebase for the symbolic calculation of Molien coefficients.
    The final simplified code found in \cref{sec:symbolic_algebra_verification} is written using this approach.
    We take responsibility for the mathematical arguments, computations, and references in this paper.
\end{aistatement}

\begin{acknowledgments}
    We thank
        Jesse Wolfson and
        Claudio Gómez-Gonzáles
    for helpful discussions.
    We are also grateful to Nate Harman, who originally pointed out the approach of counting orbits for computing Molien invariants.
    The authors were partially supported by NSF grant DMS-2342135.
\end{acknowledgments}

\section{Preliminaries}

\label{sec:prelim}
\subsection{The group \texorpdfstring{$\PSL(n, q)$}{PSL(n, q)}}
Let $n \geq 2$ and let $q = p^f$ be a prime power. Write $\SL(n, q)$ for the group of determinant $1$ matrices in $\operatorname{GL}(n,\F_q)$. 
The \defterm{projective special linear group} is
\[
    \PSL(n,q) \eqdef \SL(n,q) / Z(\SL(n,q)),
\]
where
\[
    Z(\SL(n,q))=\{\lambda I_n: \lambda \in \F_q^*, \lambda^n=1\}.
\]
Note $\abs*{Z(\SL(n,q))} = \gcd(n,q-1)$.
The natural action of $\SL(n,q)$ on the one-dimensional subspaces of $\F_q^n$ induces a faithful action of $\PSL(n,q)$ on $\P^{n-1}(\F_q)$. The group $\PSL(n,q)$ is nonabelian simple except when
$(n,q) \in \set*{(2,2), (2,3)}$.
For a review of projectivizations of group actions, see
\cite[\S1.4, p.~15]{shurmanGeometryQuintic1997}.

\subsection{Resolvent degree} \label{subsec:resolvent-degree}

All varieties are defined over $\C$.
We follow the geometric formulation of resolvent degree in \cite{farbResolventDegreeHilberts2020}.

Let $X$ and $Y$ be irreducible varieties. A \defterm{rational cover} $\pi: Y \dashrightarrow X$ is a generically finite dominant rational map. See \cite[Definition~1.2]{farbResolventDegreeHilberts2020}.

\begin{define}[Essential dimension] 
Let $\pi: Y \dashrightarrow X$ be a rational cover. The \defterm{essential dimension} of $\pi$, denoted $\ed(\pi)$, is the smallest nonnegative integer $d$ for which there exist a rational cover $\widetilde{W} \dashrightarrow W$ with $\dim(W)=d$, a dense open subset $U \subseteq X$, and a morphism $f \colon U \longrightarrow W$ such that $\pi|_U $ is isomorphic to the pullback of $\widetilde{W} \dashrightarrow W$ along $f$. Equivalently, there is a pullback diagram
\begin{diagram*}
    Y|_U \arrow[d, dashed] \arrow[r] &
    \widetilde W \arrow[d, dashed] \\
    U \arrow[r, swap, "f"] & W.
\end{diagram*}
\end{define}

\begin{define}
    [Resolvent degree]
    Let $\pi: Y \dashrightarrow X$ be a rational cover. The \emph{resolvent degree} of $\pi$, denoted $\RD(\pi)$, is the smallest nonnegative integer $d$ for which there exists a tower of rational covers
    \[
    X_r \dashrightarrow X_{r-1} \dashrightarrow \cdots \dashrightarrow X_1 \dashrightarrow X_0 =X,
\]
with $\ed(X_i \dashrightarrow X_{i-1}) \leq d$ for every $1 \le i \leq r$ together with a dominant rational map $X_r \dashrightarrow Y$ over $X$.

\end{define}

As a result, the definitions imply
\[
    \RD(\pi) \leq \ed(\pi) \leq \dim(X).
\]

\begin{define}
    [Resolvent degree of a finite group]
    Let $G$ be a finite group. A $G$-variety $X$ is \emph{primitive} if $G$ acts transitively on its irreducible components, and \emph{faithful} if the homomorphism $G \to \operatorname{Aut}(X)$ is injective. The \emph{resolvent degree} of $G$ is 
    \[
    \RD(G)\eqdef \sup \bigl \{ \RD(X \dashrightarrow X/G): X \text{ is a primitive faithful } G \text{-variety} \bigr \}.
    \]
\end{define}

\subsection{Projective representations and Schur covers} \label{subsec:schur_covers}
Let $G$ be a finite nonabelian simple group. A \emph{projective representation} of $G$ on a finite-dimensional complex vector space $V$ is a homomorphism $\overline{\rho}: G \to \PGL(V)$. 
Since $G$ is perfect, its Schur cover is unique up to isomorphism. We denote it by
\[
    \mathbf{1} \longrightarrow M(G)\longrightarrow \widetilde{G} \overset{\pi}{\longrightarrow} G \longrightarrow \mathbf{1},
\]
where $ M(G)$ is the Schur multiplier. Every projective representation $\overline{\rho}$ lifts to a linear representation $\rho: \widetilde{G} \to \GL(V)$; see \cite[Chapter~11]{isaacsCharacterTheoryFinite2006} for more details.
Thus, the following diagram commutes:
\begin{diagram*}
    \widetilde{G} \arrow[r, "\rho"] \arrow[d, "\pi"'] & \GL(V) \arrow[d] \\
    G \arrow[r, swap, "\overline{\rho}"] & \PGL(V).
\end{diagram*}
For an irreducible linear representation of $\widetilde{G}$, Schur's lemma implies that $M(G)$ acts by scalars. Therefore, its projectivization factors through $G$, and the linear representation itself descends to $G$ if and only if $M(G)$ acts trivially.
We call $\overline{\rho}$ irreducible when its linear lift $\rho$ is irreducible.

\subsection{Molien coefficients}
\label{subsec:molien-coefficients}
Let $\Gamma$ be a finite group with a representation $\rho: \Gamma \to \GL(V)$, and let $\rho^*$ denote the dual representation on $V^*$. In our application, $\Gamma$ is either $G$ or its Schur cover $\widetilde{G}$, and the induced action on the polynomial ring preserves the grading $\C[V]=\Sym(V^*)= \bigoplus_{d \geq 0}\Sym^d(V^*)$.

\begin{define}
    [Molien coefficients and series]
    The \emph{$d$th Molien coefficient} of $V$ is 
    \[
    m_d(\Gamma,V) \eqdef \dim_{\C}\left(\Sym^d(V^*)^{\Gamma}\right),
\]
and the \emph{Molien series} is 
\[
M_{\Gamma,V}(t)\eqdef \sum_{d\geq0}m_d(\Gamma,V)t^d.
\]
When $\Gamma$ is clear from context, we write $m_d(V)$ for $m_d(\Gamma,V)$.
\end{define}

\begin{prop}[Molien's formula] \label{Molien_formula}
    With the notation above, we have
    \[
    M_{\Gamma,V}(t)=\frac{1}{\abs{\Gamma}}\sum_{\gamma \in \Gamma} \frac{1}{\det(I-t \rho^*(\gamma))}, \qquad \text{and} \qquad 
    m_d(\Gamma,V)=\frac{1}{|\Gamma|}\sum_{\gamma \in \Gamma}\chi_{\Sym^d(V^*)}(\gamma).
    \]
\end{prop}
If the projectivization of $\rho$ factors through $G$, then every homogeneous invariant $f \in \Sym^d(V^*)^\Gamma$ defines a $G$-invariant projective zero locus $\mathbb{V}(f)=\{[v]\in \P(V): f(v)=0\}$.

\subsection{Bounding the resolvent degree}
\label{sec:bounding_the_resolvent_degree}
For a finite group $G$, let $\mu(G)$
denote the minimal faithful permutation degree of $G$. For homogeneous polynomials $f_1, \ldots , f_r$ on a finite-dimensional complex vector space $V$, write $\mathbb{V}(f_1, \ldots, f_r) \eqdef \{[v] \in \P(V): f_1(v)=\cdots= f_r(v)=0\}$ for their common projective zero locus.
The following theorem is based on the method of \cite[Theorem~4.7]{gomez-gonzalesGeneralizedVersalitySpecial2024}.
\begin{theorem}[{\cite[Theorem~2.2]{christoffersonResolventDegreePSU3q2025}}]
    \label{theorem:2.2:chris}
    Let $G$ be a finite nonabelian simple group with a nontrivial irreducible projective representation $\P(V)$. Let $f_1, \ldots, f_r$ be $G$-invariant homogeneous polynomials on $V$ with respective degrees $d_1 \leq \cdots \leq d_r$, such that the $f_i$ are algebraically independent from the lower-degree invariants. If $d_1 \cdots d_r < \mu(G)$ and
    $\RD(d_1 \cdots d_r) \leq {\dim V-1-r}$, then
    \[
        \RD(G) \leq \dim \mathbb{V}(f_1, \ldots, f_r) \leq \dim V-1-r .
    \]
\end{theorem}

\section{\texorpdfstring{$\PSL(n, q), n \geq 3$}{PSL(n, q), n ≥ 3}}
\label{sec:PSLn}
Throughout this section, let $G = \PSL(n,q)$ and $X = \P^{n-1}(\F_q)$, where $n \geq 3$ and $q = p^f$ is a prime power. We compute the low-degree Molien coefficients of the augmentation representation by counting $G$-orbits on multisets of points of $X$, and use them to bound $\RD(G)$.

\subsection{The permutation and augmentation representations}
\label{sec:projective_and_augmentation_rep}

Let $W \eqdef \C[X] = \bigoplus_{x \in X} \C e_x$
be the \defterm{permutation representation} associated with the natural action of $G$ on $X$.
Its \defterm{augmentation subrepresentation} is
\[
    V = \set*{
        \sum_{x \in X}a_xe_x \in W: \sum_{x \in X}a_x = 0
    }.
\]
Let $u=\sum_{x \in X}e_x$. Then the line $\C u$ is the trivial subrepresentation, and $W=\C
u \oplus V \cong \mathbf{1} \oplus V$, with $\dim(V)=|X|-1=\frac{q^n-q}{q-1}$.

\begin{prop} \label{lem:PSL-double-transitive}
    The action of $G$ on $X$ is doubly transitive. Consequently, $V$ is irreducible.
\end{prop}
\begin{proof}
    Given two ordered pairs of distinct projective points, choose representatives $v_1,v_2$, and $w_1, w_2$, and extend each pair to a basis of $\F_q^n$. Let $A \in \GL(n,q)$ send the first basis to the second. Since $n \geq 3$, we can replace the third target basis vector $w_3$ by $\det(A)^{-1}w_3$ to get a map of determinant $1$ that still sends $v_1,v_2$ to $w_1,w_2$. The image of this map in $G$ sends the first ordered pair to the second, which proves double transitivity, and irreducibility of $V$ follows from the standard criterion for augmentation representations~\cite[Exercise~2.6]{serreLinearRepresentationsFinite1977}.
\end{proof}

The $G$-invariant bilinear form $\langle e_x,e_y \rangle=\delta_{xy}$ identifies $W$ with $W^*$. Since $V=u^\perp$ and $\langle u, u \rangle=|X|\neq 0$, its restriction to $V$ is nondegenerate, so $V \cong V^*$ as well. Therefore, $m_d(V)=\dim(\Sym^d(V)^G)$.
In particular, $m_0(V) = 1$, and since $V$ is nontrivial and irreducible, $m_1(V) = 0$.

By \cite[Theorem~3.1]{tiepMinimalCharactersFinite1996}, $\dim(V)$ is the minimal degree of a nontrivial irreducible projective complex representation of $G$, with the exceptions $(n,q) \in \{(3,2),(3,4),(4,2),(4,3)\}$. These groups have smaller representations and are treated separately at the end of the section. However, the Molien coefficients below apply to $V$ for every $n \geq 3$.

\subsection{Permutation representations and multisets}
\label{sec:multisets}
For $d \geq 0$, let 
\[
    \Mult_d(X) \eqdef \set*{
        a : X \longrightarrow \Z_{\geq 0}
            : \sum_{x \in X} a(x) = d
    }
\]
denote the set of $d$-element multisets of $X$, where $a(x)$ is the multiplicity of $x$ in the multiset.

\begin{prop}
    \label{prop:molien-multiset-difference}
    For every $d \geq 1$, 
    \[
            m_d(V) = |\Mult_d(X)/G| - |\Mult_{d-1}(X)/G|
        .
    \]
\end{prop}
\begin{proof}
    For each $a \in \Mult_d(X)$, define $m_a=\prod_{x \in X}e_x^{a(x)} \in \Sym^d(W).$ These monomials form a basis of $\Sym^d(W)$, and $g\cdot m_a=m_{g \cdot a}$. Thus, there is a natural $G$-equivariant isomorphism $\Sym^d(W) \cong_G \C[\Mult_d(X)]$.
    The coefficients of an invariant vector in a permutation representation are constant on each $G$-orbit, so the orbit sums form a basis of its invariant subspace. Since $W \cong W^*$, it follows that
    $m_d(W) = \dim \paren*{ \Sym^d(W)^G } = |\Mult_d(X)/G|$.
    As for the augmentation representation, applying the decomposition $W \cong \mathbf{1} \oplus V $ to the dual, we get $W^* \cong \mathbf{1}\oplus V^*$, and hence $    \Sym^d(W^*) \cong \bigoplus_{i=0}^d \Sym^i(V^*)$.
    Finally, taking $G$-invariants and dimensions gives $m_d(W)=\sum_{i=0}^d m_i(V) $, and subtracting the corresponding identity for $d-1$, we get
    $m_d(V) = m_d(W)-m_{d-1}(W) = |\Mult_d(X)/G| - |\Mult_{d-1}(X)/G|$.
\end{proof}

\subsection{Molien coefficients}
\label{molien_psln}
Let $Q_4$ be the set of unordered four-point subsets of $\P^1(\F_q)$, and write $C(q)=|Q_4/\PGL(2,q)|$.

\begin{prop}\label{prop:molien_PSLn}
    Let $V$ be the augmentation representation associated with the natural action of $G=\PSL(n,q)$ on $X=\P^{n-1}(\F_q)$, where $n \geq 3$. Then
    \[
    m_2(V)=1, \qquad m_3(V)=2,
    \]
    and 
    \[
        m_4(V) =
        \begin{cases}
            C(q)+2+\gcd(3,q-1), & n=3, \\
            C(q)+4, & n \geq 4.
        \end{cases}
    \]
\end{prop}
\begin{proof}[Proof of the quadratic and cubic]
    A two-element multiset has the form $\{x,x\}$ or $\{x,y\}$ with $x\neq y$. Each type forms one orbit by transitivity and double transitivity, respectively. Therefore, $|\Mult_1(X)/G|=1$ and $|\Mult_2(X)/G|=2$.

    A three-element multiset has one, two, or three distinct points. The first two cases form one orbit each by transitivity and double transitivity.
    For the three distinct points we have 2 possibilities: collinear or noncollinear points.
    In the collinear case, choose representatives $v_1,v_2,v_1+v_2$ with $v_1, v_2$ linearly independent. In the noncollinear case, choose three linearly independent representatives.
    Given two ordered triples of the same type, extend the first two representatives in each collinear triple, or all three in each noncollinear triple, to bases. Let $A$ be the linear map sending the first basis to the second.
    The determinant of $A$ can be adjusted on the complementary basis vector in the collinear case, or by rescaling one of the target representatives in the noncollinear case. Therefore, $G$ is transitive on the ordered triples of each type.
    Moreover, the collinearity type is preserved.
    Indeed, if the representatives $v_1, v_2, v_3$ are noncollinear, then their span is 3-dimensional and elements of $G$ will preserve this dimension, and hence preserve their noncollinearity.
    Since collinearity is preserved, we have exactly four orbits on $\Mult_3(X)$. Applying \cref{prop:molien-multiset-difference} gives $m_2(V)=2-1=1$, and $m_3(V)=4-2=2$.
\end{proof}

For the quartic calculation, we first determine the number of $\PSL(3,q)$-orbits on four-point subsets of $\P^2(\F_q)$ with no three points collinear. 
\begin{lemma}\label{lem:four-points-P2}
    Let $\mathcal{F}$ be the set of unordered four-point subsets of $\P^2(\F_q)$ with no three collinear. Then 
    \[
        |\mathcal{F}/ \PSL(3,q)| = \gcd(3,q-1).
    \]
\end{lemma}
\begin{proof}
    Let $K=\PGL(3,q)$ and $H=\PSL(3,q)$. The group $K$ acts transitively on $\mathcal{F}$. Fix the projective frame
    $F=\{[e_1],[e_2],[e_3],[e_1+e_2+e_3]\} \in \mathcal{F}$,
    and let $K_F$ be its stabilizer in $K$.
    Consider the surjective homomorphism $\overline{ \det}: K \longrightarrow \F_q^* / (\F_q^*)^3$, such that $[A] \longmapsto \det(A) \pmod{(\F_q^*)^3}$.
    This is well-defined because replacing $A$ by $\lambda A$ multiplies its determinant by $\lambda^3$. Its kernel is $H$, so $K/H \cong \F_q^*/ (\F_q^*)^3$, and $[K:H]=\gcd(3,q-1)$.

    Since $H$ is normal in $K$, the number of $H$-orbits on $\mathcal{F}\cong K/K_F$ is $ [K:HK_F]$. To show that this equals $[K:H]$, it remains to prove that $K_F \subseteq H$.
    
    A projective transformation is uniquely determined by its action on a projective frame, and every permutation of the four frame points extends to a projective transformation. Hence $ K_F\cong S_4$. The image of $K_F$ under $\overline{\det}$ lies in a group of order $1$ or $3$, but every transposition has order $2$, so its image is trivial. Since transpositions generate $S_4$, we obtain $\overline{\det}(K_F)=1$, and therefore $K_F \subseteq H$. Consequently, $|\mathcal{F}/H|= [K:H]= \gcd(3,q-1)$.
\end{proof}

\begin{proof}[Proof of the quartic in \cref{molien_psln}]
By \cref{prop:molien-multiset-difference} and the cubic calculation, it remains to count the orbits of $\Mult_4(X)$ and subtract $4$.

The multisets with repeated points have the forms $\{x,x,x,x\}$, $\{x,x,x,y\}$, $\{x,x,y,y\}$, or $\{x,x,y,z\}$, where distinct letters denote pairwise distinct points. The first three forms contribute one orbit each by transitivity and double transitivity. The last contributes two orbits, depending on collinearity of $x$, $y$, and $z$. Therefore, there are five total orbits for multisets with less than four distinct points. 

Now let $S=\{x_1,x_2,x_3,x_4\}$ consist of four distinct points, and choose representatives $x_i=[v_i]$.
Since $G$ preserves the dimension of their span, we consider the following cases.

\smallskip
\noindent
\emph{Case 1: four collinear points.}
The representatives span a two-dimensional subspace, and the points lie on a projective line $L \cong \P^1(\F_q)$. Any linear isomorphism between two such subspaces extends to an element of $\GL(n,q)$. Since $n \geq 3$, its determinant can be adjusted on a complementary basis vector. Therefore, this case gives exactly $C(q)$ orbits under $G$.

\smallskip
\noindent
\emph{Case 2: three-dimensional span with exactly three collinear points.}
 After a change of basis and rescaling representatives, the configuration has the form $ \{[e_1],[e_2],[e_1+e_2],[e_3]\}$. The representative $e_3$ of the point outside the line can be rescaled to adjust the determinant without changing any of the projective points. Therefore, this case contributes one orbit. 
    
\smallskip
\noindent
\emph{Case 3: three-dimensional span with no three collinear points.}
The four points form a projective frame in their plane. If $n \geq 4$, their span is a proper subspace of $\F_q^n$, so the determinant of a map between two frames can be adjusted on a complementary basis vector. This gives one orbit.
If $n=3$, \cref{lem:four-points-P2} gives $\gcd(3,q-1)$ orbits.

\smallskip
\noindent
\emph{Case 4: four-dimensional span.}
This case occurs only when $n \geq 4$. The representatives are linearly independent, so after a change of basis, the configuration has the form $\{[e_1],[e_2],[e_3],[e_4]\}$. Rescaling one target representative adjusts the determinant without changing its projective point. Hence the case contributes one orbit. 
Combining all the counts gives
\[
    | \Mult_4(X)/G |
    =
    \begin{cases}
        C(q)+6+\gcd(3,q-1), & n=3, \\
        C(q)+8, & n\geq 4,
    \end{cases}
\]
and subtracting $|\Mult_3(X)/G|=4$ gives the stated formula for $m_4(V)$.
\end{proof}

It remains to compute $C(q)$. We identify $\P^1(\F_q)$ with $\F_q \cup \{\infty\}$. The action of $\PGL(2,q)$ is sharply $3$-transitive; see \cite[Theorem~3.1(i)]{hollmannAssociationSchemesAction2006}. Therefore, given an ordered quadruple $(x_1,x_2,x_3,x_4)$ of distinct points, there is a unique $g \in \PGL(2,q)$ sending the first three points to $\infty, 0, 1$, respectively.
 The image $\lambda=g(x_4)$ belongs to $\Omega \eqdef \F_q \setminus{\{0,1\}}$ and is the \emph{cross-ratio} of the ordered quadruple. 

For an unordered four-point set, however, the value of $\lambda$ depends on the choice of ordering. Permuting the four points replaces $\lambda$ by one of the six values $\lambda, 1-\lambda,  \frac{1}{\lambda}, \frac{1}{1-\lambda}, \frac{\lambda-1}{\lambda}, \frac{\lambda}{\lambda-1}$;
 see \cite[p.~14]{araujoOrbitsPrimitive$k$homogenous2018}. These transformations define an  $S_3$-action on $\Omega$. Hence two unordered four-point subsets of $\P^1(\F_q)$ are projectively equivalent if and only if their cross-ratio parameters lie in the same $S_3$-orbit. Thus $C(q)=| \Omega/ S_3|$.
 
\begin{prop}\label{prop:cross-ratio-count}
    For every prime power $q$, 
    \[
        C(q)
        = \frac16\begin{cases}
            {q+5}, & q \equiv1 \pmod 6,\\[4pt]
            {q-2}, & q \equiv 2\pmod6,\\[4pt]
            {q+3}, & q \equiv 3 \pmod 6,\\[4pt]
            {q+2}, & q \equiv 4 \pmod 6,\\[4pt]
            {q+1}, & q \equiv 5 \pmod 6.
        \end{cases}
    \]
\end{prop}

\begin{proof}
    Apply Burnside's lemma to the action of $S_3$ on $\Omega$. If $\tau$ is a transposition and $\sigma$ a $3$-cycle, then $C(q)=\frac{1}{6}\left(q-2+3|\operatorname{Fix}(\tau)|+2|\operatorname{Fix}(\sigma)| \right)$. We may take $\tau(\lambda)=1-\lambda$. A fixed point therefore satisfies $\lambda=1-\lambda$, which has the unique solution $\lambda=\frac{1}{2}$ when $q$ is odd, and no solution if $q$ is even. 
For a $3$-cycle, take $\sigma(\lambda)=\frac{1}{1-\lambda}$. Its fixed points satisfy $\lambda^2-\lambda+1=0.$ 
If $\operatorname{char}(\F_q)\neq 3$, substituting $\mu=-\lambda$ gives $\mu^2+\mu+1=0$, whose roots are the nontrivial cube roots of unity. Thus there are two fixed points when $q \equiv 1 \pmod{3}$ and none when $q \equiv 2 \pmod{3}$.
In characteristic $3$, the polynomial is $(\lambda+1)^2$ so there is one fixed point. 
Substituting these fixed-point counts into Burnside's formula and combining the parity of $q$ with its residue modulo $3$ gives the stated cases.
\end{proof}

\subsection{Resolvent degree bounds for \texorpdfstring{$\PSL(n,q)$}{PSL(n,q)}} \label{sec:rd-psln}
We now use the Molien coefficients from \cref{molien_psln}
to bound the resolvent degree of $\PSL(n,q)$. Write
$d(n,q) \eqdef \dim(V) = (q^n - q)/(q - 1)$.
For $(n,q) \neq (4,2)$, the minimal faithful permutation degree is
\[
    \mu(\PSL(n,q)) = \frac{q^n-1}{q-1} = d(n,q)+1;
\]
see \cite[Table~4]{guestMaximumOrdersElements2013c}.

Since $m_2(V)=1$, there is a unique quadric up to scalars; denote it by $Q$. As $m_1(V)=0$, the cubic invariants cannot be a product of lower-degree invariants, and in degree $4$, the space of quartic invariants modulo $Q^2$ will have dimension $m_4(V)-1$. We follow the convention of \cite[Notation~4.5 and Remark~4.6]{gomez-gonzalesGeneralizedVersalitySpecial2024}.

    \RDforPSLn*

\begin{proof}
Write $d=d(n,q)$, and let 
\[
r=\min\left\{m_4(V)-1,\,
       \left\lfloor\log_4\frac{4(d+2)}{73}\right\rfloor\right\}.
\]
By \cref{prop:molien_PSLn}, $m_4(V)\geq 3$ and $d\geq 72$ imply that $r\geq 1$. Choose the invariant quadric $Q$, two invariant cubics, and $r$ invariant quartics to be jointly algebraically independent, so their product of degrees is $D=18 \cdot 4^r$. Since $r \leq 4^{r-1}$, by the definition of $r$ we get 
\[
D+r= 18 \cdot 4^r+r \leq \frac{73}{4}\cdot 4^r \leq d +2.
\]
 If $r=1$, then $D=72 \leq d$; if $r\geq2$, we get $D \leq d+2-r\leq d$. Consequently, $D< d+1=\mu(G)$.
Moreover, $D \geq 72$, so Sutherland's bound \cite[Theorem~3.7]{sutherlandUpperBoundsResolvent2021}, $\RD(N) \leq N-6$ for $N \geq 21$, gives 
\[
\RD(D) \leq D-6 \leq d-4-r=d-1-(3+r).
\]
Therefore, \cref{theorem:2.2:chris} gives the stated bound. 
\end{proof}

It remains to consider the cases outside the uniform ranges, so we begin with the known bounds. For completeness, we include the exceptional cases for $\PSL(2,q)$ here as well.
The identifications
$\PSL(2,4)\cong\PSL(2,5)\cong A_5$,
$\PSL(2,9)\cong A_6$,
$\PSL(3,2)\cong\PSL(2,7)$,
and $\PSL(4,2)\cong A_8$ give 
\[
    \RD(\PSL(2,4))=\RD(\PSL(2,5))=1, \qquad \RD(\PSL(2,7))=\RD(\PSL(3,2))=1,
\]
\[
    \RD(\PSL(2,9))\leq 2 \qquad\text{and} \qquad \RD(\PSL(4,2))\leq 4.
\]
These bounds follow from the classical bounds for alternating groups. See \cite[\S2]{sutherlandSummaryKnownBounds2023}.
Similarly, \cite[Proposition~4.13]{farbModularFunctionsResolvent2019} gives the bound for $\PSL(2,7)$.
As for $\PSL(2, 11)$, the bound $\RD(\PSL(2,11)) \leq 2$ was established in \cite[Appendix~A]{sutherlandSummaryKnownBounds2023}.

\RDforExceptionalPSL*
\begin{proof}
    For the five pairs $(3,3),(3,5),(3,7),(5,2),(6,2)$,
    the natural permutation representations have degrees $13,31,57,31, 63$, respectively. Since $G$ embeds in $S_{\mu(G)}$, we have $\RD(G) \leq \RD(\mu(G))$
    by \cite[Lemma~3.13]{farbResolventDegreeHilberts2020}.
    Using $\RD(13) \leq 8$ \cite[\S2]{sutherlandSummaryKnownBounds2023} and $\RD(N) \leq N-6$ for $N\geq 21$ from \cite[Theorem~3.7, p.~10]{sutherlandUpperBoundsResolvent2021}, we obtain  $\RD(\PSL(3,3) )\leq 8$, $ \RD(\PSL(3,5)) \leq 25$, $\RD(\PSL(3,7))\leq 51$, $\RD(\PSL(5,2))\leq 25$, and $\RD(\PSL(6,2)) \leq 57$.
    
    For $\PSL(3,4)$, Tiep and Zalesskii give an irreducible projective complex representation of dimension $6$ \cite[Table~II]{tiepMinimalCharactersFinite1996}. Using GAP, we get $m_6(V)=2$, but we can only choose one sextic to satisfy the conditions $6 < \mu(\PSL(3,4))=21$ and $\RD(6)\leq 2< 4$. Therefore, $\RD(\PSL(3,4))\leq 4$.
    
    For $\PSL(4,3)$, we have an irreducible projective representation of dimension $26$ \cite{tiepMinimalCharactersFinite1996}, and $m_2=1, m_3=1$ and $m_4=2$, again using GAP. Then we get $D=2\cdot 3 \cdot 4=24 < \mu(\PSL(4,3))=40$, and $\RD(24) \leq 24-6 \leq 26-1-3$. Therefore, using \cref{theorem:2.2:chris}, we get $\RD(\PSL(4,3)) \leq 22.$

    For $\PSL(2,17)$, we have the irreducible complex representation of dimension $9$, with $m_2=1$ and $m_3=1$. Then $D=6 < \mu(\PSL(2,17))=18$ and $\RD(6)\leq 2<6$ imply that $\RD(\PSL(2,17))\leq 6$.

    Finally, for $\PSL(2,41)$, a nontrivial irreducible representation $V$ of $\SL(2,41)$ of minimal degree has dimension $20$. Since $41 \equiv 17 \pmod{24}$, then $m_4(V)=1$. Moreover, the conditions $4 < \mu(\PSL(2,41))=42$ and $\RD(4)=1$ imply that $\RD(\PSL(2,41))\leq 18$.
\end{proof}

\section{\texorpdfstring{$\PSL(2, q)$}{PSL(2, q)}}
\label{sec:PSL2}

Throughout this section, let $G = \PSL(2,q)$ where $q \geq 4$ is a prime power, and let $\widetilde{G}$ be its Schur cover. We compute the low-degree Molien coefficients needed for \cref{theorem:2.2:chris} from the characters of $\widetilde{G}$.

\subsection{The projective representation and symmetric-power characters}
\label{sec:PSL2-character-setup}

For $q=4$ and $q=9$ the
Schur multipliers have orders $2$ and $6$, respectively. The corresponding minimal projective degrees are $2$ and $3$, determined in \cite[Lemma~5.2, p.~438]{landazuriMinimalDegreesProjective1974}, and the resolvent degree bounds for these groups are recalled in \cref{sec:rd-psln}. Therefore, for this section we assume $q \notin \{4,9\}$ and $\widetilde{G}=\SL(2,q)$.

For even $q$, take $V=V_\theta$, an irreducible representation of $\widetilde{G}=G$ of dimension $q-1$, where $\theta$ is the nontrivial character of the norm-one torus in $\F_{q^2}^*$, taken up to inversion. For odd $q$, take $V$ with either one of the two irreducible characters $\omega_o^\pm$ of $\widetilde{G}$, both of degree $(q-1)/2$. In both cases $\dim(V)$ attains the lower bound for the degree of a nontrivial projective representation of $G$ over $\C$ in \cite[Theorem, p.~419]{landazuriMinimalDegreesProjective1974}. We write $m_d(V)=\dim_{\C}\bigl(\Sym^d(V^*)^{\widetilde{G}}\bigr)$.

\begin{lemma}
\label{lem:central-character}
Suppose $z\in Z(\widetilde G)$ acts on a complex representation $V$ by $\omega I_V$. If $0\neq f\in\Sym^d(V^*)^{\widetilde G}$, then $\omega^d=1$.
\end{lemma}

\begin{proof}
By invariance and homogeneity, we have $f(v)=(z\cdot f)(v)=f(\omega^{-1}v)=\omega^{-d}f(v)$. Since $f \neq 0$, it follows that $\omega^d=1$.
\end{proof}

For odd $q$, the kernel of $\widetilde{G}\to G$ is $\{\pm I\}$, so by Schur's lemma and the character tables in \cite[\S6.2 and~6.4]{adams_character_2002}, we have $\omega_o^{\pm}(-I)/\dim V= (-1)^{(q+1)/2}$.
If $q \equiv 3 \pmod 4$, then $V$ descends to $G$ and $m_d(V)=m_d(G,V)$. However, if $q \equiv 1 \pmod {4}$, then $-I$ acts as $-I_V$, so only $\P(V)$ descends to $G$ and \cref{lem:central-character} gives $m_d(V)=0$ for every odd $d$. The smallest nontrivial ordinary representation of $G$ in this case has degree $(q+1)/2$.

For $g \in \widetilde{G}$, let $\psi=\chi_{V^*}$. By Newton's identities, we get

\[
\chi_{\Sym^2(V^*)}(g)
=
\frac{1}{2}
\left(
\psi(g)^2+\psi(g^2)
\right),
\]
\[
\chi_{\Sym^3(V^*)}(g)
=
\frac{1}{6}
\left(
\psi(g)^3
+3\psi(g)\psi(g^2)
+2\psi(g^3)
\right),
\]
and
\[
\chi_{\Sym^4(V^*)}(g)
=
\frac{1}{24}
\left(
\psi(g)^4
+6\psi(g)^2\psi(g^2)
+3\psi(g^2)^2
+8\psi(g)\psi(g^3)
+6\psi(g^4)
\right).
\]

By \cref{Molien_formula}, averaging these characters over $\widetilde{G}$ gives $m_2(V),m_3(V),m_4(V)$
\cite[\S3.4.1, Theorem~3.4.2]{derksenComputationalInvariantTheory2015}.
\cref{app:PSL2-power-maps} records the power maps used in these averages, and \cref{app:PSL2-molien}
gives the quadratic class sum for odd $q$ and the Sage code for all
three degrees in both characteristics.

\subsection{Molien coefficients}
\label{sec:PSL2-molien}
\begin{prop}
    \label{prop:PSL2-molien-odd}
    Let $q\geq5$ be an odd prime power, with $q\neq9$, and let $V$ be either of the two representations of $\SL(2,q)$ of degree $(q-1)/2$ fixed in \cref{sec:PSL2-character-setup}. Then
    \[
        m_2(V)=0, \qquad 
        m_3(V)=
        \begin{cases}
        1, & q\equiv3\pmod8,\\
        0, & q\equiv1,5,7\pmod8,
        \end{cases}
    \]
   and
    \[
    m_4(V)= \left\lfloor \frac{q}{24} \right\rfloor + \epsilon_q, \qquad \epsilon_q=\begin{cases}
        1, & q \equiv 7,13,19,23 \pmod {24},\\
        0, & \text{otherwise.}
    \end{cases}
    \]
    
\end{prop}

\begin{proof}
 Let $\zeta$ be the quadratic character of $\F_q^*$ extended by $\zeta(0)=0$.

 Using the character $\omega_o^{\pm}$ in \cite[\S6.2, p.~9]{adams_character_2002} together with the power maps of \cref{app:PSL2-power-maps}, the class-by-class calculation in \cref{app:PSL2-molien} gives $m_2(V)=0$,
\[
m_3(V)
=
\frac{
(1-\zeta(-1))(1-\zeta(2))}{4}, \qquad \text{and} \qquad m_4(V)
=
\frac{
q+\zeta(-1)
\bigl(
8\zeta(3)-6\zeta(2)-3
\bigr)
}{24}.
\]
Since $\zeta(-1)=-1\iff q\equiv3\pmod4$, and $\zeta(2)=-1\iff q\equiv3,5\pmod8$, the expression for $m_3(V)$ is $1$ when
$q\equiv3\pmod8$, and $0$ otherwise. Its vanishing when $q \equiv 1 \pmod 4$ also follows from \cref{lem:central-character}.

For the quartic coefficient, let $a_q=\zeta(-1)(8\zeta(3)-6\zeta(2)-3)$. We have $|a_q|\leq 17<24$ so $|m_4(V)-\frac{q}{24}|<1$. But since $m_4(V)$ is an integer, it follows that $m_4(V) \in \left\{\left\lfloor \frac{q}{24}\right\rfloor, \left\lceil \frac{q}{24}\right\rceil\right\}$. Direct substitution shows that $a_q>0$ when $q \equiv 7,13, 19,23 \pmod {24}$, and $a_q<0$ in the remaining possible residue classes, which proves the given formula. The symbolic calculations for the cubic and quartic can be found in \cref{app:PSL2-molien}.

\end{proof}

\begin{prop}
\label{prop:PSL2-molien-even}
Let $q=2^f\geq8$, and let $V_\theta$ be the degree-$(q-1)$ representation of $G=\PSL(2,q)$, where $\theta$ is the character of the norm-one torus $T$, taken up to inversion. For odd $f$, let $T_3$ be the subgroup of $T$ of order $3$. Then $m_2(V_\theta)=1$, $m_3(V_\theta)=0$, and 
\[
    m_4(V_\theta)
    =
    \frac16\begin{cases}
        {q+2}, & f \text{ even},\\
        {q-2},
        & f \text{ odd and }\theta|_{T_3}=1,\\
        {q+4},
        & f \text{ odd and }\theta|_{T_3}\neq1.
    \end{cases} 
\]
\end{prop}

\begin{proof}
    Let $\chi=\chi_{V_\theta}$. In the notation of \cref{tab:SL2-even-classes},
    the character values are
    \[
        \chi(I)=q-1, \qquad
        \chi(N)=-1, \qquad
        \chi(c_3(x))=0, \qquad
        \chi(c_4(z))=-\bigl(\theta(z)+\theta(z^{-1})\bigr),
    \]
    as given in \cite[\S6.2, p.~10]{adams_character_2002}.
    Using these values and the power maps in \cref{app:power-maps-even}, the class sums give
    \[
    m_2(V_\theta)=
    \frac{1}{2(q+1)}+\frac12+\frac{q}{2(q+1)}=1, \qquad m_3(V_\theta)=\frac{1}{6}-\frac{1}{2}+\frac{1}{3}=0.
    \]
    For the quartic coefficient, the identity and unipotent classes contribute $(q+2)/24$ and $(q+2)/8$, respectively. Among the semisimple classes, only the class of elements of order three can contribute. If $f$ is even, then $3 \mid (q-1)$, so this class is split and its contribution is zero. Therefore, $m_4(V_\theta)=(q+2)/6$.
    If $f$ is odd, then $3 \mid (q+1)$, and the class is represented by $c_4(z)$, where $z$ generates $T_3$. Its contribution is $-(\theta(z)+\theta(z)^{-1})/3$, so 
    \[
        m_4(V_\theta)
        =\frac{q+2}{6}-\frac{\theta(z)+\theta(z)^{-1}}{3}.
    \]
    If $\theta|_{T_3}=1$, then $m_4(V_\theta)=(q-2)/6$. Otherwise, $\theta(z)$ is a primitive cube root of unity, so $\theta(z)+\theta(z)^{-1}=-1$, giving $m_4(V_\theta)=(q+4)/6$.

\end{proof}
Since these representations are nontrivial and irreducible, then $m_1=0$. In degree $4$, the space of new quartics has dimension $m_4(V)$ for odd $q$ and $m_4(V)-1$ for even $q$. 

\subsection{Resolvent-degree bounds}
\label{sec:PSL2-RD}
For even $q\geq 8$ and odd $q \geq 13$, the minimal permutation degree of $G$ is $\mu(G)=q+1$ \cite[Table~4]{guestMaximumOrdersElements2013c}. For the closed-form bounds we use $r \leq 4^{r-1}$ for integers $r \geq 0$ and the Bring-Hamilton bound $\RD(D)\leq D-4$ for $D \geq 5$ \cite[\S2]{sutherlandSummaryKnownBounds2023}.

\begin{theorem}
\label{thm:PSL2-RD-even}
Let $q=2^f \geq 8$, and take $V=V_\theta$ as in \cref{prop:PSL2-molien-even} with $\theta|_{T_3} \neq 1$ when $f$ is odd. Set 
\[
R(q)\eqdef  \max \{r \in \Z_{\geq 0}: r \leq m_4(V)-1, \; 2\cdot 4^r < q+1, \; \RD(2\cdot 4^r) \leq q-3-r\}.
\]
If the invariant quadric and $R(q)$ invariant quartics can be chosen with common zero locus of codimension $1+R(q)$ in $\P(V)$, then 
\[
\RD(\PSL(2,q)) \leq q-3-R(q) \leq
q-3- \left \lfloor \log_4 \left (\frac{4(q+1)}{9}\right) \right \rfloor.
\]
\end{theorem}

\begin{proof}

By \cref{prop:PSL2-molien-even}, we may choose a representation $V$ of dimension $q-1$ with one invariant quadric and $m_4-1$ new quartic invariants. Then \cref{theorem:2.2:chris} gives $
\RD(\PSL(2,q)) \leq q-3-R(q)$.

    To obtain the explicit bound, define $D=2 \cdot 4^r$ and  $r= \left \lfloor \log_4 \left (4(q+1)/9\right) \right \rfloor $. For this choice of $V$, \cref{prop:PSL2-molien-even} gives $ m_4(V)-1= (q-4)/6$ and $(q-2)/6$ for even and odd $f$, respectively.
    Since $4(q+1)/9 < q=2^f$, we have $r < f/2$. Hence $ r \leq f/2-1$ when $f$ is even, and $r \leq  (f-1)/2$ when $f$ is odd. 
    
    For $f \geq 3$, we get $r \leq m_4(V)-1$. Since $r \geq 1$, the Bring-Hamilton bound gives $\RD(D) \leq D-4$. Moreover, since $r \leq 4^{r-1}$, $ 2 \cdot 4^r +r \leq (9/4)4^r \leq q+1$. Therefore, 
    \[
    \RD(D) \leq D-4 \leq q-3-r=\dim(V)-1-(r+1).
    \]
    Since $r\geq 1$, then $D < q+1=\mu(G)$, so the hypotheses of \cref{theorem:2.2:chris} are satisfied, and
    \[
        \RD(\PSL(2,q)) \leq q-3-r.
        \qedhere
    \]
\end{proof}

\begin{theorem}
\label{thm:PSL2-RD-odd}
Let $q\geq13$ be an odd prime power, and let $V$ be either of the two representations of $\SL(2,q)$ of degree $(q-1)/2$ from \cref{prop:PSL2-molien-odd}. Write $m_i=m_i(V)$, and define 
\[
R(q)\eqdef \max \{r \in \Z_{\geq 0}: r \leq m_4, \; 3^{m_3}\cdot 4^r < q+1, \; \RD(3^{m_3}\cdot 4^r ) \leq \frac{q-3}{2}-m_3-r\}.
\]
Then $\RD(\PSL(2,q)) \leq \frac{q-3}{2}-m_3-R(q)$.
In particular, for $q \notin \{17, 41\}$,
\[
\RD(\PSL(2,q)) \leq \begin{cases}
    \displaystyle \frac{q-5}{2}-\left \lfloor \log_4 \left (\frac{2(q+3)}{13} \right) \right \rfloor\ , & q \equiv 3 \pmod 8, \\[4mm]
    \displaystyle
    \frac{q-3}{2}-  \left \lfloor \log_4 \left (\frac{2(q+5)}{5} \right) \right \rfloor , & q \equiv 1,5,7 \pmod 8.
\end{cases}
\]
\end{theorem}

\begin{proof}
    By \cref{prop:PSL2-molien-odd}, there are $m_3$ invariant cubics and $m_4$ invariant quartics. We may choose $R(q)$ invariant quartics which, together with the invariant cubic when $m_3=1$, are algebraically independent. Then \cref{theorem:2.2:chris} gives $\RD(\PSL(2,q)) \leq \frac{q-3}{2}-m_3-R(q)$.
    For the explicit bounds, assume $q \notin \{17,41\}$, and define 
    \[
    r=  \left \lfloor \log_4 \left ( \frac{2(q+5-2m_3)}{4 \cdot 3^{m_3}+1}\right ) \right \rfloor.
    \]
    For $13\leq q<79$, direct substitution in \cref{prop:PSL2-molien-odd} gives $r \leq m_4(V)$. Moreover, when $q \geq 79$, we have $r \leq \log_4 \frac{2(q+5)}{5} \leq \frac{q-17}{24} \leq m_4(V)$.
    Let $D=3^{m_3}\cdot 4^r$. The cases $(m_3,r)= (1,0)$ and $(0,1)$ satisfy the required conditions directly, using $\RD(3)=\RD(4)=1$. Otherwise, combining the Bring-Hamilton bound $\RD(D) \leq D-4$ and the fact that $r \leq 4^{r-1}$, we get 
    \[
        D+r
        \leq \paren*{ 3^{m_3}+\frac{1}{4} }4^r \leq \frac{q+5}{2}-m_3.
    \]
    Therefore, $D< q+1$, and $\RD(D)\leq \frac{q-3}{2}-m_3-r$. Substituting into the general bound gives the two explicit forms.
    
\end{proof}

\appendix
\section{Conjugacy classes and power maps for \texorpdfstring{$\SL(2,q)$}{SL(2,q)} and \texorpdfstring{$\PSL(2, q)$}{PSL(2, q)}}
\label{app:PSL2-power-maps}

Let $q$ be a prime power and $S=\SL(2,q)$, of order $q(q^2-1)$. We follow the notation presented in \cite[\S6.2]{adams_character_2002}. The split and nonsplit tori have cyclic parameter groups $\F_q^*$ and $E^1=\ker(N_{\F_{q^2}/\F_q})$, of orders $(q-1)$ and $(q+1)$, respectively. Let $c_3(x)$ denote the class of $\diag(x,x^{-1})$, and $c_4(z)$ the nonsplit class with eigenvalues $(z,z^{-1})$, where parameters are taken up to inversion. The power maps for these classes for $j \geq 1$ are 
\[
c_3(x)^j=c_3(x^j), \qquad c_4(z)^j=c_4(z^j),
\]
such that the parameter $t=\pm 1$ represents the class of $tI$.

\subsection{Odd characteristic}
\label{app:SL2-odd-classes}

Let $q=p^f$ be odd and fix a non-square $\Delta \in \F_q^*$. The center of $S$ is $Z(S)=\pm I$, and the four non-semisimple classes are represented by
\[
c_2(\varepsilon,\gamma) = \begin{pmatrix} \varepsilon & \gamma\\ 0 & \varepsilon \end{pmatrix}, \qquad \varepsilon\in \{\pm1\}, \quad \gamma\in\{1,\Delta\}.
\]
For fixed $\varepsilon$, two nonzero parameters give the same class exactly when their ratio is a square. Passing to $\PSL(2,q)$ identifies the classes of $g$ and $-g$. In particular, the semisimple parameters in the quotient are taken up to sign and inversion.
\cref{tab:SL2-odd-classes} gives the classes in $S$ used in \cref{prop:PSL2-molien-odd}.
\begin{table}[ht]\centering
    \begin{papertable}{colspec={l c c c}}
        Class & Number of classes & $\lvert C_S(g)\rvert$ & Class size
        \\
        $\pm I$
        & $2$
        & $q(q^2-1)$
        & $1$
        \\
        $c_2(\varepsilon,\gamma)$
        & $4$
        & $2q$
        & $(q^2-1)/{2}$
        \\
        $c_3(x),\; x \neq \pm 1 $
        & $(q-3)/{2}$
        & $q-1$
        & $q(q+1)$
        \\
        $c_4(z), \; z \neq \pm 1$
        & $(q-1)/2$
        & $q+1$
        & $q(q-1)$
    \end{papertable}
    \caption{Conjugacy classes of $\SL(2,q)$ for odd $q$.}
    \label{tab:SL2-odd-classes}
\end{table}
Taking the $j$th power of the representative of the unipotent class gives
\[
c_2(\varepsilon, \gamma)^j= \begin{pmatrix}
    \varepsilon^j & j \varepsilon^{j-1}\gamma \\ 0 & \varepsilon^j
\end{pmatrix}.
\]
Therefore, $c_2(\varepsilon, \gamma)^3=\varepsilon I$ in characteristic $3$. As for the noncentral powers, \cref{tab:unipotent-square-map} gives the residues for which the square class of $\gamma$ is preserved, while in other residues it is interchanged. The prime field criteria in \cite[Theorems~9.2, 9.6, and~9.10]{burtonElementaryNumberTheory2010} now give the following entries. 

\begin{table}[htbp]\centering

    \begin{papertable}{
        columns = {c},
        column{1} = {l},
    }
        \SetCell[r=2]{l,m} $j$ & \SetCell[r=2]{c,m} $c_2(\varepsilon,\gamma)^j$ &
        \SetCell[c=2]{c} Square class of $\gamma$ preserved & \\
        & & $\varepsilon=1$ & $\varepsilon=-1$\\
        $2$ & $c_2(1,2\varepsilon\gamma)$ &
        $q\equiv1,7\pmod8$ & $q\equiv1,3\pmod8$\\
        $3,\ p\ne3$ & $c_2(\varepsilon,3\gamma)$ &
        \SetCell[c=2]{c} $q\equiv1,11\pmod{12}$ & \\
        $4$ & $c_2(1,4\varepsilon\gamma)$ &
        all odd $q$ & $q\equiv1\pmod4$\\
    \end{papertable}
    \caption{Noncentral powers of the non-semisimple classes for odd \(q\).}
    \label{tab:unipotent-square-map}
\end{table}

Let $g$ be noncentral semisimple with parameter of order $d$. Then $g^j$ is central only when $d\mid 2j$. In this case we have $g^j=I$ if $d\mid j$, and $g^j=-I$ otherwise. If the torus has order divisible by $d>2$, then the $\varphi(d)$ parameters of order $d$ will form $\varphi(d)/2$ inverse pairs. \cref{tab:noncentral_powers} shows the results with the dashes denoting noncentral powers. Note that in characteristic three, neither torus contains elements of order $3$ or $6$.

\begin{table}[htbp]
\centering
\begin{papertable}{colspec={l c c c c c c}}
$d$ & Split if & Nonsplit if & Classes & $g^2$ & $g^3$ & $g^4$\\
$3$ & $q\equiv1\pmod3$ & $q\equiv2\pmod3$ & $1$ & -- & $I$ & --\\
$4$ & $q\equiv1\pmod4$ & $q\equiv3\pmod4$ & $1$ & $-I$ & -- & $I$\\
$6$ & $q\equiv1\pmod6$ & $q\equiv5\pmod6$ & $1$ & -- & $-I$ & --\\
$8$ & $q\equiv1\pmod8$ & $q\equiv7\pmod8$ & $2$ & -- & -- & $-I$\\
\end{papertable}
\caption{Noncentral semisimple classes with a central square, cube, or
fourth power for odd $q$.}
\label{tab:noncentral_powers}
\end{table}

\subsection{Even characteristic}
\label{app:power-maps-even}
Let $q=2^f \geq 8$. Then $G=\PSL(2,q)=S$. The unique nontrivial unipotent class has representative $N=I+u$ with $u \neq 0$ and $u^2=0$, so $N^2=N^4=I$ and $N^3=N$. \cref{tab:SL2-even-classes} gives the class data we used in \cref{prop:PSL2-molien-even}.

\begin{table}[ht]
\centering
\begin{papertable}{colspec={l c c c}}
Class
& Number of classes
& \(\lvert C_G(g)\rvert\)
& Class size
\\
\(I\)
& \(1\)
& \(q(q^2-1)\)
& \(1\)
\\
\(N\)
& \(1\)
& \(q\)
& \(q^2-1\)
\\
\(c_3(x)\)
& \((q-2)/2\)
& \(q-1\)
& \(q(q+1)\)
\\
\(c_4(z)\)
& \(q/2\)
& \(q+1\)
& \(q(q-1)\)
\end{papertable}
\caption{Conjugacy classes of \(\SL(2,q)\) for \(q\) even.}
\label{tab:SL2-even-classes}
\end{table}

Since $q-1$ and $q+1$ are odd, squaring and taking fourth powers will permute the semisimple classes within each family. Since $2^f \equiv(-1)^f \pmod 3$, then exactly one torus contains elements of order $3$. Its two parameters of order $3$ are inverses and give the unique nonidentity class whose cube is $I$. Moreover, this class is split when $f$ is even; however, when $f$ is odd, it is $c_4(z)$, where $z$ generates the subgroup $T_3 \subset E^1$ from \cref{prop:PSL2-molien-even}.

\section{Detailed Calculations of Molien Coefficients}
\label{app:PSL2-molien}
This section will be used in \cref{prop:PSL2-molien-odd} and \cref{prop:PSL2-molien-even}, with the conjugacy classes and power maps from \cref{app:PSL2-power-maps}.

\subsection{Odd characteristic}
\label{app:molien-odd}
Let $S=\SL(2,q)$ with $q\neq 9$ an odd prime power, and set $n=\frac{q-1}{2}$. We use either one of the two degree-$n$ characters $\omega_o^{\pm}$ from \cite[\S6.2]{adams_character_2002}. Let $\zeta:\F_q^* \rightarrow \pm 1$ denote the quadratic character. Thus
\[
    \zeta(a)=\begin{cases}
    1 & a \text{ is a square in } \F_q^*,\\
    -1 & a \text{ is a nonsquare in } \F_q^*. 
    \end{cases}
\]
Let $\beta=\zeta(-1)$ and choose $\tau \in \C$ such that $\tau^2=\beta q$. The quantity $\tau$ appears in the character values on the non-semisimple classes. Its choice will not affect the Molien coefficients since the terms involving it will cancel when we add the square classes $1$ and $\Delta$. Let $\sigma= \pm 1$. Following \cite{adams_character_2002}, we obtain the following character values 
\[
    \begin{papertable}{
        columns = {c},
        column{1} = {l},
        cells = {mode = math},
    }
    & I & -I & c_2(\varepsilon,\gamma) & c_3(x) & c_4(z) \\
    \chi & n & -\beta n
        & \dfrac{\varepsilon}{2}\left(-\zeta(\varepsilon) + \sigma\zeta(\gamma)\tau\right)
        & 0 & -\chi_0(z), \\
    \end{papertable}
\]
where $\chi_0$ is the nontrivial quadratic character of $E^1$. 
Equivalently, $\chi_0(z)=z^{(q+1)/2}$. 

For $d=2,3,4$, we will write $H_d(g)=\chi_{\Sym^d(V)}(g)$, and since the multiplicity of the trivial representation does not change between $V$ and its dual, we will use $\chi$ to denote $\chi_{V^*}$. Therefore 
\[
m_d(V)=\frac{1}{|S|}\sum_C |C| H_d(C), \qquad |S|=q(q^2-1),
\]
where $C$ runs over all conjugacy classes of $S$.

We now compute $m_2(V)$.
We use $H_2(g) = \frac12 \paren*{\chi(g)^2+\chi(g^2)}$.
For $I$, we get $H_2(I)= \frac12 \paren*{n^2+n}$.
Since $\chi(-I) = -\beta n$ and $(-I)^2=I$, we also have
$H_2(-I)= \frac12 \paren*{ (-\beta n)^2+n }$. Thus the two scalar classes contribute 
\[
    H_2(I)+H_2(-I)=n(n+1).
\]
For the remaining class families, using the character values above together with the square maps from \cref{app:SL2-odd-classes}, we obtain 
\[
\sum_{\varepsilon=\pm 1}\sum_{\gamma \in \{1, \Delta\}} H_2(c_2(\varepsilon, \gamma))= \frac{\beta q-1}{2}, \qquad \sum_{[x]} H_2(c_3(x))=-\frac{1+\beta}{4}\, n,
\]
and 
\[
\sum_{[z]} H_2(c_4(z))=\frac{1-\beta}{4} (n+1).
\]
Multiplying by the corresponding class sizes from \cref{tab:SL2-odd-classes} gives 
\[
    |S|m_2(V) = n(n+1)+\frac{q^2-1}{2} \left(\frac{\beta q -1}{2}\right)  -
    q(q+1)\frac{1+\beta}{4}n
    +
    q(q-1)\frac{1-\beta}{4}(n+1).
\]
Then substituting $n=(q-1)/2$ and simplifying gives $m_2(V)=0$.

\subsection{Symbolic Algebra Verification}
\label{sec:symbolic_algebra_verification}
We use SageMath to carry out the class sum of \cref{app:molien-odd} in both odd and even characteristic.
For a class representative $g$, the function \texttt{H} applies Newton's identities to $\chi(g),\chi(g^2),\chi(g^3),\chi(g^4)$ to obtain the characters of the second, third, and fourth symmetric powers at $g$.

The function \texttt{molien\_by\_residue} keeps $q$ symbolic and uses the residue $r\equiv q\pmod{24}$ to select the relevant cases in the power maps of \cref{app:PSL2-power-maps}.
It weights each class contribution by the class size and divides the sum by $|\SL(2,q)|=q(q^2-1)$, returning $(m_2(V),m_3(V),m_4(V))$ as formulas in $q$.
When $q=2^f$ with $f$ odd, the argument $k$ distinguishes the two possibilities for the torus character $\theta$ in \cref{prop:PSL2-molien-even}.
Use $k=3$ when $\theta$ is trivial on the subgroup $T_3$ of order $3$, and the default $k=1$ otherwise.
\begin{sage}
def H(a, b, c, d):
    """Compute (H_2, H_3, H_4) from chi(g), ..., chi(g^4) as in Sec. 4.1."""
    a, b, c, d = map(SR, (a, b, c, d))
    return vector(SR, [
        (a^2 + b)/2,
        (a^3 + 3*a*b + 2*c)/6,
        (a^4 + 6*a^2*b + 3*b^2 + 8*a*c + 6*d)/24,
    ])


def molien_by_residue(r, k=1):
    """Return symbolic (m2, m3, m4); r is q modulo 24."""
    r = ZZ(r) % 24
    q = SR.var('q')
    split = vector(SR, [0, 0, 0])
    nonsplit = vector(SR, [0, 0, 0])

    # The proof of Proposition 4.3 gives the character values for even q.
    if r % 2 == 0:
        scalar = H(q-1, q-1, q-1, q-1)
        # Appendix A.2 gives N^2 = N^4 = I and N^3 = N.
        unipotent = (q^2-1)*H(-1, q-1, -1, q-1)

        theta_t = SR.var('theta_t')
        generic_nonsplit = H(*[-(theta_t^j + theta_t^(-j)) for j in (1, 2, 3, 4)])
        generic_nonsplit = generic_nonsplit.simplify_full()
        # Start with (1, 0, 0) for each of the q/2 nonsplit classes (Table 4).
        nonsplit = (q/2)*generic_nonsplit

        if r == 16:                    # f even: one split class of order 3
            split = H(0, 0, q-1, 0)
        else:                          # f odd: one nonsplit class of order 3
            chi_order3 = -2 if k % 3 == 0 else 1
            # Replace the generic cube trace -2 by chi(I) = q-1 (Prop. 4.3).
            nonsplit += (H(chi_order3, chi_order3, q-1, chi_order3)
                         - H(chi_order3, chi_order3, -2, chi_order3))

    else:
        n = (q-1)/2
        beta = 1 if r % 4 == 1 else -1           # zeta(-1)
        alpha = 1 if r % 8 in (1, 7) else -1     # zeta(2)
        gamma = 0 if r % 3 == 0 else (1 if r % 12 in (1, 11) else -1)
        tau = sqrt(beta*q)

        def U(e, delta):
            # Appendix B.1 gives chi(c2(e, gamma)) with delta = zeta(gamma).
            return e*(-(1 if e == 1 else beta) + delta*tau)/2

        scalar = H(n, n, n, n) + H(-beta*n, n, -beta*n, n)
        unipotent = vector(SR, [0, 0, 0])
        # Table 2 gives the noncentral powers. In characteristic 3 the cube is e*I.
        for e in (1, -1):
            ze = 1 if e == 1 else beta
            for delta in (1, -1):
                cube = (n if e == 1 else -beta*n) if gamma == 0 else U(e, gamma*delta)
                unipotent += H(U(e, delta), U(1, alpha*ze*delta),
                               cube, U(1, ze*delta))
        unipotent *= (q^2-1)/2

        # Table 3 lists the central powers for the contributing orders 3, 4, 6, 8.
        if r % 4 == 1:                 # one split class of order 4
            split += H(0, -beta*n, 0, n)
        else:                          # one nonsplit class of order 4
            c = 1 if r % 8 == 3 else -1
            nonsplit += H(c, -beta*n, c, n)
        if r % 8 == 1:                 # two split classes of order 8
            split += 2*H(0, 0, 0, -beta*n)
        if r % 8 == 7:                 # H is independent of the sign chi(g)
            nonsplit += 2*H(1, -1, 1, -beta*n)
        if r % 3 == 1:                 # one split class each of orders 3, 6
            split += H(0, 0, n, 0) + H(0, 0, -beta*n, 0)
        if r % 3 == 2:                 # one nonsplit class each of orders 3, 6
            nonsplit += H(-1, -1, n, -1) + H(beta, -1, -beta*n, -1)

    # Molien's average (Proposition 2.5) uses the class sizes in Tables 1 and 4.
    total = scalar + unipotent + q*(q+1)*split + q*(q-1)*nonsplit
    order_SL2 = q*(q^2-1)
    return tuple((total / order_SL2).simplify_full())
\end{sage}

\end{document}